\documentclass[11pt,a4paper]{article}

\usepackage[a4paper,margin=24mm]{geometry}
\usepackage{lmodern}
\usepackage{microtype}
\usepackage{amsmath,amssymb,amsthm,mathtools}
\usepackage{booktabs}
\usepackage{tabularx}
\usepackage{xcolor}
\usepackage{hyperref}

\definecolor{primary}{RGB}{24,62,115}
\hypersetup{
  colorlinks=true,
  linkcolor=primary,
  citecolor=primary,
  urlcolor=primary,
  pdftitle={Quantitative Stability for Maximal Induced Matchings in Outerplanar Graphs of Girth at Least Five},
  pdfauthor={Minjun Park}
}

\theoremstyle{plain}
\newtheorem{theorem}{Theorem}[section]
\newtheorem{proposition}[theorem]{Proposition}
\newtheorem{lemma}[theorem]{Lemma}
\newtheorem{corollary}[theorem]{Corollary}

\theoremstyle{definition}
\newtheorem{definition}[theorem]{Definition}

\theoremstyle{remark}

\numberwithin{equation}{section}

\newcommand{\cM}{\mathcal{M}}
\newcommand{\disjcup}{\sqcup}

\title{\textbf{Quantitative Stability for Maximal Induced Matchings in Outerplanar Graphs of Girth at Least Five}}
\author{Minjun Park\\
  \small Department of Medicine, Sapporo Medical University, Japan\\
  \small \href{mailto:bluebluerize900@gmail.com}{bluebluerize900@gmail.com}\\
  \small ORCID: \href{https://orcid.org/0009-0002-5305-3491}{0009-0002-5305-3491}}
\date{}

\begin{document}

\maketitle

\begin{abstract}
Let $m(G)$ be the number of inclusion-maximal induced edge matchings of a finite simple graph $G$, and let $\tau(G)$ be the minimum number of vertices whose deletion leaves a disjoint union of five-cycles, including the empty graph. We prove that every outerplanar graph $G$ without a triangle or a four-cycle as a subgraph satisfies
\[
  5^{(|V(G)|-\tau(G))/5}\le m(G)\le 5^{|V(G)|/5}(10001/10000)^{-\tau(G)}.
\]
The lower bound holds for every finite simple graph. Consequently, $m(G)^5\le5^{|V(G)|}$, with equality precisely for disjoint unions of five-cycles, and a sequence in the stated class has asymptotically optimal logarithmic growth rate if and only if its pentagon-deletion defect is sublinear in its order. The result is a vertex-deletion stability statement, not an unrestricted edge-edit statement.

The proof uses weighted strong induction. Selected-edge residual bijections and terminal-free injections supply original-vertex charges; leaf configurations are controlled by a hereditary slack transfer and a two-witness correction, while outerplanar ears are handled by conditioned covers and exact coefficient bounds. A Lean formalization checks the stated inequalities within an explicit finite simple-arc outer-face model.
\end{abstract}



\section{Introduction}

An \emph{induced matching} in a finite simple graph $G$ is an edge set $M \subseteq E(G)$ whose endpoints induce a $1$-regular subgraph: distinct edges in $M$ share no endpoint, and no edge of $G$ joins endpoints of two distinct edges in $M$. Such a matching is \emph{inclusion-maximal} (or simply \emph{maximal}) if no edge in $E(G)\setminus M$ can be added to $M$ while preserving this property. Note that maximality is defined with respect to set inclusion rather than cardinality; we count all inclusion-maximal induced matchings of $G$, regardless of size.

Gupta, Raman, and Saurabh~\cite[Thm.~4]{Gupta2012} proved $m(G)\le10^{n/5}$ for arbitrary $n$-vertex graphs. For triangle-free graphs, Basavaraju, Heggernes, van 't Hof, Saei, and Villanger~\cite{Basavaraju2016} established the sharp bound $m(G)\le3^{n/3}$, attained by disjoint unions of $K_{3,3}$. Since $K_{3,3}$ contains $4$-cycles and is not outerplanar, it is natural to ask how much the optimal exponential base decreases when both short cycles and non-outerplanar structures are forbidden. Related results for $K_4$-free, $K_5$-free, and connected graphs are discussed in Section~\ref{sec:related}.

Throughout this paper, a graph is \emph{outerplanar} in the standard geometric sense: it admits a plane drawing by simple noncrossing edge arcs in which every vertex lies on the boundary of the same unbounded face. Such a graph may be disconnected, have isolated vertices, or be acyclic. We interpret ``girth at least five'' as the absence of $C_3$ and $C_4$ as subgraphs (not merely as induced subgraphs); forests are therefore included under the standard convention of infinite girth.

The extremal rate $5^{1/5}$ is realized by the five-cycle $C_5$, which has precisely five maximal induced matchings, one for each edge. We measure departure from a disjoint union of such cycles by the minimum vertex-deletion distance $\tau(G)$. Our upper bound gives an explicit multiplicative loss for every unit of this defect; a general induced-subgraph extension argument supplies a complementary lower bound. Equality alone would not provide such a quantitative estimate.

Although equality is attained by disconnected unions of five-cycles, the same exponential base remains optimal for connected graphs; see Corollary~\ref{cor:connected-growth}. The stability result concerns vertex deletion, not unrestricted edge edits.

The proof uses weighted strong induction on $|V(G)|$. A selected-edge residual is counted bijectively, whereas deletion of an unused terminal supplies only an injection. We charge every residual deletion to vertices of the original graph. For a graph with a leaf, hereditary local estimates and a two-witness correction give a strict weighted bound without requiring outerplanarity. Otherwise, an outer-face embedding yields a degree-two ear; six-family and specialized short-ear covers control all non-neutral cases, and an isolated five-cycle is removed exactly. Section~\ref{app:stability} combines these reductions; Appendices~\ref{app:topology}--\ref{app:two-witness} give the geometric and combinatorial details.

\section{Preliminaries and Main Result}

For a finite simple graph $G$, write $V = V(G)$, $n = |V|$, and $E(G)$ for its vertex set, order, and edge set. For $v \in V(G)$, let $N_G(v)$ and $N_G[v] = N_G(v) \cup \{v\}$ denote its open and closed neighborhoods in $G$, omitting the subscript when $G$ is clear from context. For $S \subseteq V(G)$, let $G[S]$ denote the induced subgraph on $S$.

\begin{definition}[Maximal induced matchings]
A set $M \subseteq E(G)$ is an \emph{induced matching} if every two distinct edges $xy, uv \in M$ have four distinct endpoints and none of the four cross-edges $xu, xv, yu, yv$ belongs to $E(G)$. Two edges are \emph{compatible} if they form an induced matching, and \emph{incompatible} (or \emph{conflicting}) otherwise. An induced matching $M$ is \emph{inclusion-maximal} if every $e \in E(G) \setminus M$ is incompatible with at least one edge $f \in M$. Set
\[
  \cM(G) = \{ M \subseteq E(G) : M \text{ is an inclusion-maximal induced matching} \},
  \qquad m(G) = |\cM(G)|.
\]
\end{definition}

\begin{definition}[Pentagon deletion defect]\label{def:stability-defect}
For a finite graph $G$, let $\tau(G)$ be the minimum cardinality of a vertex set $S$ for which $G-S$ is a disjoint union of five-cycles. The empty graph, obtained by deleting all vertices if necessary, is allowed.
\end{definition}

\begin{theorem}[Quantitative stability]\label{thm:stability}
Let $G$ be a finite simple outerplanar graph containing neither $C_3$ nor $C_4$ as a subgraph. Write $n=|V(G)|$, $\alpha=5^{1/5}$ and $z_0=10001/10000$. Then
\begin{equation}\label{eq:stability}
  \alpha^{n-\tau(G)}\le m(G)\le \alpha^n z_0^{-\tau(G)}.
\end{equation}
Equality in the upper bound holds if and only if $G$ is a disjoint union of five-cycles, including the empty graph. The lower bound in~\eqref{eq:stability} holds for every finite simple graph.
\end{theorem}

Equivalently, the upper bound has the exact integer form
\[
  m(G)^5\,10001^{5\tau(G)}
  \le 5^n\,10000^{5\tau(G)}.
\]
The proof and its exact coefficient bounds are given in Section~\ref{app:stability}.

\begin{theorem}[Sharp bound and equality characterization]\label{thm:main}
Under the hypotheses of Theorem~\ref{thm:stability},
\begin{equation}\label{eq:T}
  m(G)^5\le5^n,
\end{equation}
with
\begin{equation}\label{eq:E}
  m(G)^5=5^n \iff G\cong\bigsqcup_{i=1}^{k}C_5
  \quad\text{for some }k\ge0.
\end{equation}
Here $k=0$ denotes the empty graph, not a single isolated vertex.
\end{theorem}
\begin{proof}
The upper bound follows from~\eqref{eq:stability}, since $z_0>1$ and $\tau(G)\ge0$. If equality holds in~\eqref{eq:T}, then $z_0^{-\tau(G)}\ge1$, so $\tau(G)=0$ and $G$ is a disjoint union of five-cycles. Conversely, each $C_5$ has five maximal induced matchings and counts multiply over components, including the empty union.
\end{proof}

\begin{corollary}[Entropy-rate stability]\label{cor:stability-entropy}
For every graph in Theorem~\ref{thm:stability},
\[
  \tau(G)\log z_0\le n\log\alpha-\log m(G)\le\tau(G)\log\alpha.
\]
Consequently, for any sequence of such graphs with $|V(G_i)|\to\infty$,
\[
  \frac{\log m(G_i)}{|V(G_i)|}\longrightarrow\log\alpha
  \quad\Longleftrightarrow\quad
  \tau(G_i)=o(|V(G_i)|).
\]
\end{corollary}
\begin{proof}
The lower bound in~\eqref{eq:stability} implies $m(G)>0$. Taking logarithms in both inequalities gives the displayed two-sided estimate. Divide by $|V(G_i)|$ and use $\log z_0>0$.
\end{proof}

\paragraph{A limit on the universal stability constant.}
Let $z_*$ be the supremum of the $z\ge1$ for which $m(G)\le\alpha^{|V(G)|}z^{-\tau(G)}$ holds for every graph in Theorem~\ref{thm:stability}. The theorem gives $z_*\ge10001/10000$. For $C_8$, each edge is compatible with the three edges at cyclic distances $3,4,5$. Three pairwise compatible edges cannot fit around the cycle, so all compatible pairs are maximal and every singleton extends; hence $m(C_8)=8\cdot3/2=12$. Every proper induced subgraph of $C_8$ is acyclic, while $C_8$ itself is not a five-cycle, so $\tau(C_8)=8$. Therefore
\[
 \frac{10001}{10000}\le z_*\le
 \frac{5^{1/5}}{12^{1/8}}=:\beta,\qquad
 \frac{1011338045151}{10^{12}}<\beta<
 \frac{1011338045152}{10^{12}}.
\]
The displayed enclosure follows from the corresponding integer-power comparisons using $\beta^{40}=5^8/12^5$; it encloses the upper-bound constant $\beta$, not $z_*$ itself.

\begin{lemma}[Disjoint unions, isolated vertices, and sharpness]\label{lem:components}
For vertex-disjoint graphs $G_1$ and $G_2$,
\[
  m(G_1 \disjcup G_2) = m(G_1) m(G_2).
\]
Deleting an isolated vertex leaves $m(G)$ unchanged. The empty graph satisfies $m(\emptyset) = 1$, while $m(C_5) = 5$. Consequently, every disjoint union $kC_5$ ($k \ge 0$) attains equality in~\eqref{eq:T}.
\end{lemma}

\begin{proof}
The restriction of a maximal induced matching of $G_1 \disjcup G_2$ to each component is maximal, since any compatible edge in that component would extend the matching in $G_1 \disjcup G_2$. Conversely, the union of maximal induced matchings from $G_1$ and $G_2$ is maximal. An isolated vertex is incident with no edge, so removing it does not affect $\cM(G)$. In $C_5$, any two distinct edges share a vertex or are joined by an edge, so the maximal induced matchings are precisely the five singletons $\{e\}$ ($e \in E(C_5)$).
\end{proof}

Throughout the paper we set
\[
  \alpha = 5^{1/5}, \qquad q = \alpha^{-1} = 5^{-1/5}, \qquad s = \frac{29}{40}.
\]
Comparing fifth powers directly gives the exact inequalities $2/3 < q < s < 1$, since $5(2/3)^5 = 160/243 < 1 < 5(29/40)^5$. All rational inequalities appearing below are verified exactly in rational arithmetic; decimal approximations are included solely for intuition.

\section{Structural and Counting Reductions}

\subsection{Selected-edge residual bijection and terminal-free injection}

For an edge $e = uv \in E(G)$, define its \emph{residual vertex set} and \emph{residual induced subgraph} by
\[
  R_e = V(G) \setminus \bigl(N_G[u] \cup N_G[v]\bigr), \qquad G_e = G[R_e].
\]

\begin{lemma}[Selected-edge residual bijection]\label{lem:residual}
For every edge $e \in E(G)$,
\begin{equation}\label{eq:residual}
  \bigl|\{ M \in \cM(G) : e \in M \}\bigr| = m(G_e).
\end{equation}
\end{lemma}

\begin{proof}
Map each $M \in \cM(G)$ containing $e$ to $M \setminus \{e\}$. Every edge of $M \setminus \{e\}$ is compatible with $e$, so both of its endpoints lie in $R_e$; thus $M \setminus \{e\} \subseteq E(G_e)$, and maximality in $G$ implies maximality in $G_e$. Conversely, for any $N \in \cM(G_e)$, the set $N \cup \{e\}$ is an induced matching in $G$, and any edge of $G$ compatible with $N \cup \{e\}$ must in particular be compatible with $e$, hence lie in $G_e$, contradicting maximality of $N$. These two maps are mutual inverses.
\end{proof}

\begin{lemma}[Terminal-free injection]\label{lem:terminal-free}
For any fixed distinct vertices $u, v \in V(G)$, restricting those matchings in $\cM(G)$ that contain no edge incident with $u$ or $v$ yields an injection into $\cM(G - \{u, v\})$.
\end{lemma}

\begin{proof}
Every such matching uses only edges of $G - \{u, v\}$. If an edge of $G - \{u, v\}$ were compatible with the restricted matching, it would also extend the matching in $G$. Thus the restriction is maximal in $G - \{u, v\}$, and the map is trivially injective. (It need not be surjective, as a maximal matching of $G - \{u, v\}$ may leave an edge incident with $u$ or $v$ unblocked in $G$.)
\end{proof}

\subsection{Outerplanar embeddings, noncrossing circular orders, and ears}

A \emph{noncrossing circular order} on $V(G)$ places the vertices of $G$ in cyclic order on a circle so that no two edges have alternating endpoints along the circle.

\begin{proposition}[Outerplanar embeddings and noncrossing circular orders]\label{prop:order}
A finite simple graph $G$ admits a plane outer-face embedding if and only if $V(G)$ admits a noncrossing circular order.
\end{proposition}

The forward implication extracts the cyclic order from the facial boundary of the unbounded face in each $2$-connected block and combines blocks inductively across cut vertices and connected components; the converse realizes a noncrossing circular order by straight chords. A complete proof using the Jordan curve theorem and facial-boundary and crosscut properties~\cite[Prop.~4.2.6 and Lem.~4.1.2(ii)]{Diestel2017} is given in Appendix~\ref{app:topology}.

\begin{lemma}[Degree-two ear]\label{lem:ear}
Let $G$ be a nonempty finite simple graph admitting a noncrossing circular order, with $\delta(G) \ge 2$ and no $C_3$ or $C_4$ subgraph. Then there exist an integer $k \ge 0$ and pairwise distinct vertices $c_0, c_1, \dots, c_{k+4} \in V(G)$ such that $c_i c_{i+1} \in E(G)$ for $0 \le i \le k+3$, $c_0 c_{k+4} \in E(G)$, and
\[
  N_G(c_i) = \{c_{i-1}, c_{i+1}\} \qquad (1 \le i \le k+3).
\]
\end{lemma}

\begin{proof}[Proof sketch]
Fix a noncrossing linear ordering $v_0, \dots, v_{n-1}$ of $V(G)$. Since $\delta(G) \ge 2$, there exists an edge $v_i v_j$ with $j - i \ge 2$; choose one minimizing $j - i$. Noncrossing forbids edges from $\{v_{i+1}, \dots, v_{j-1}\}$ to vertices outside $[i, j]$, and minimality of $j - i$ forbids any nonconsecutive edge inside $[i, j]$. Together with $\delta(G) \ge 2$, this forces $N_G(v_t) = \{v_{t-1}, v_{t+1}\}$ for all $i < t < j$. Absence of $C_3$ and $C_4$ gives $j - i + 1 \ge 5$, so setting $k = j - i - 4 \ge 0$ yields the desired ear. Full details appear in Appendix~\ref{app:topology}.
\end{proof}

Notice that the terminal degrees $d = \deg_G(c_0)$ and $e = \deg_G(c_{k+4})$ are at least two, but need not be at least three; the case $d = e = 2$ and $k = 0$ is precisely what governs equality in Theorem~\ref{thm:main}.

\section{Ear Charges and Numerical Reduction}\label{sec:ear-numerical}

\subsection{Path counts and the six-term ear bound}

Let $P_r$ denote the path with $r$ edges ($r+1$ vertices), and set $A_r=m(P_r)$. For $r\ge5$, every maximal induced matching of $P_r$ selects exactly one of its first three edges, and applying Lemma~\ref{lem:residual} to each choice yields the recurrence
\begin{equation}\label{eq:path-rec}
  A_0 = A_1 = 1, \quad A_2 = 2, \quad A_3 = A_4 = 3, \qquad
  A_r = A_{r-3} + A_{r-4} + A_{r-5} \quad (r \ge 5).
\end{equation}
Its initial values are $1, 1, 2, 3, 3, 4, 6, 8, 10, 13, 18, \dots$.

Fix $1\le z\le z_0$ and write $\Phi(J)=\alpha^{|V(J)|}z^{-\tau(J)}$ and $t=(29/40)z_0=290029/400000$, so $qz\le t<1$. For the current graph $G$, assume the weighted induction hypothesis
\begin{equation}\label{eq:weighted-IH}
 m(G[S])\le\Phi(G[S])\qquad\text{for every }S\subsetneq V(G). \tag{WIH}
\end{equation}
Fix a degree-two ear $c_0,\ldots,c_{k+4}$ from Lemma~\ref{lem:ear}, and write $u=c_0$, $v=c_{k+4}$, $d=\deg_G(u)$, and $e=\deg_G(v)$.
Every matching $M \in \cM(G)$ satisfies at least one of six conditions: it selects $uv$; it selects $uc_1$; it selects $vc_{k+3}$; it selects an external edge incident with $u$; it selects an external edge incident with $v$; or it selects no edge incident with either $u$ or $v$. By the union bound (disjointness of these six families is not required), Lemmas~\ref{lem:residual} and~\ref{lem:terminal-free} give the following estimate.

\begin{lemma}[Six-term charged ear bound]\label{lem:six-term}
Let $G$ be a triangle-free graph with $\delta(G)\ge2$ satisfying~\eqref{eq:weighted-IH}, and let $c_0,\ldots,c_{k+4}$ be a degree-two ear with terminal degrees $d,e$. Then
\begin{equation}\label{eq:six-term}
\begin{aligned}
 \frac{m(G)}{\Phi(G)}\le{}&
 A_k t^{k+1+d+e}+A_k t^{k+3+d}+A_k t^{k+3+e}\\
 &+(d-2)A_{k+1}t^{k+4+d}+(e-2)A_{k+1}t^{k+4+e}
 +A_{k+2}t^{k+5}.
\end{aligned}
\end{equation}
Terms with vanishing coefficient are omitted. Every active exponent is a nonnegative integer not exceeding $n$.
\end{lemma}

\begin{proof}
Let $D = \{c_0, \dots, c_{k+4}\}$, $X_u = N_G(u) \setminus D$, and $X_v = N_G(v) \setminus D$. Since each internal vertex $c_i$ ($1 \le i \le k+3$) has $N_G(c_i) = \{c_{i-1}, c_{i+1}\}$, we have $N_G(u) \cap D = \{v, c_1\}$ and $N_G(v) \cap D = \{u, c_{k+3}\}$, so $|D| = k+5$, $|X_u| = d-2$, and $|X_v| = e-2$. Because $G$ is triangle-free and $uv \in E(G)$, the sets $D$, $X_u$, and $X_v$ are pairwise disjoint. In particular,
\[
  n \ge |D| + |X_u| + |X_v| = k + 1 + d + e.
\]

We bound each of the six families in turn:
\begin{enumerate}
  \item Selecting $uv$ leaves the separated $k$-edge path on $\{c_2,\dots,c_{k+2}\}$ and removes $D\cup X_u\cup X_v$ from the outside graph, charging $L_0=k+1+d+e\le n$ vertices. The path contributes the ordinary factor $A_k$, and the weighted residual bound~\eqref{eq:stability-transfer} gives contribution at most $A_k\Phi(G)t^{L_0}$.
  \item Selecting $uc_1$ (respectively $vc_{k+3}$) leaves the separated $k$-edge path on $\{c_3,\dots,c_{k+3}\}$ (respectively $\{c_1,\dots,c_{k+1}\}$) and removes $D\cup X_u$ (respectively $D\cup X_v$) from the outside graph, charging $L_1=k+3+d\le L_0$ (respectively $L_2=k+3+e\le L_0$). The contributions are at most $A_k\Phi(G)t^{L_1}$ and $A_k\Phi(G)t^{L_2}$.
  \item For each $x\in X_u$, selecting $ux$ leaves a separated $(k+1)$-edge path on $\{c_2,\dots,c_{k+3}\}$. Since $\delta(G)\ge2$, $x$ has a neighbor $y\ne u$. The prescribed internal degrees rule out $y\in\{c_1,\dots,c_{k+3}\}$, and triangle-freeness rules out $y=v$ and $y\in X_u$. Thus $y\notin D\cup X_u$; it is deleted in $G_{ux}$, so the outside graph avoids $D\cup X_u\cup\{y\}$, of size $L_3=k+4+d\le n$ when $d>2$. The $d-2$ choices contribute at most $(d-2)A_{k+1}\Phi(G)t^{L_3}$. The symmetric $v$-edge contribution has loss $L_4=k+4+e$.
  \item Matchings selecting no edge incident with $u$ or $v$ inject, by Lemma~\ref{lem:terminal-free}, into $\cM(G-\{u,v\})$. This graph is the disjoint union of the $(k+2)$-edge path on $\{c_1,\dots,c_{k+3}\}$ and $G[V\setminus D]$. The outside loss is $L_5=|D|=k+5\le n$, and the contribution is at most $A_{k+2}\Phi(G)t^{L_5}$.
\end{enumerate}
Summing the six bounds via the union bound yields~\eqref{eq:six-term}, and every active charge $L_i$ satisfies $L_i \le n$.
\end{proof}

\subsection{The ear-counting polynomial}

Write $\ell=k+3\ge3$ for the number of internal ear vertices. Then~\eqref{eq:six-term} gives $m(G)\le\Phi(G)F_\ell(t;d,e)$, where for $0<x<1$,
\begin{equation}\label{eq:Fl}
  F_\ell(x;d,e)=x^\ell\Bigl[
    A_{\ell-3}\bigl(x^{d+e-2}+x^d+x^e\bigr)
    +A_{\ell-2}\bigl((d-2)x^{d+1}+(e-2)x^{e+1}\bigr)
    +A_{\ell-1}x^2
  \Bigr].
\end{equation}

Each $A_j$ is an ordinary path count; the weighted induction is applied to the outside induced graph with the path vertices included in the original-vertex loss. The short-ear covers are detailed in Appendix~\ref{app:short-ears}.

\section{Weighted Induction and Stability}\label{app:stability}

We prove Theorem~\ref{thm:stability} for each fixed $1\le z\le z_0$, using the weight $\Phi$ and the rational $t=290029/400000$ from Section~\ref{sec:ear-numerical}. Thus $qz\le t<1$. We ultimately take $z=z_0$; all deletions and degree counts refer to vertices of the original graph unless explicitly stated otherwise.

\subsection{Defect and weighted residuals}

For disjoint components, $\tau$ is additive: every retained five-cycle lies in one component, and conversely optimal retained unions in the components can be combined. In particular, deleting an isolated $C_5$ leaves $\tau$ unchanged and divides both $m$ and $\alpha^n$ by $5$.

If $H$ is an induced subgraph of a finite graph $G$, every member of $\cM(H)$ extends to a member of $\cM(G)$. Two different members of $\cM(H)$ cannot have a common extension: their union would be an induced matching in $H$, contradicting maximality of either one. Hence $m(H)\le m(G)$. An optimal deletion leaves $r=(n-\tau(G))/5$ five-cycles, and therefore
\begin{equation}\label{eq:stability-lower-proof}
  m(G)\ge 5^r=\alpha^{n-\tau(G)}.
\end{equation}
This lower bound requires neither outerplanarity nor a girth hypothesis.

For every $S\subseteq V(G)$, deleting $S$ and then an optimal deletion set in $G-S$ proves
\begin{equation}\label{eq:stability-defect-drop}
  \tau(G)\le |S|+\tau(G-S).
\end{equation}
Assume the weighted induction hypothesis~\eqref{eq:weighted-IH}. If a matching family injects into $\cM(G-S)$ and $|S|=h>0$, then its size is at most
\begin{equation}\label{eq:stability-transfer}
  \alpha^{n-h}z^{-\tau(G-S)}\le \Phi(G)(qz)^h\le \Phi(G)t^h.
\end{equation}
A factor counting matchings on a separated path remains an \emph{ordinary} path count; the weighted induction is applied to the outside graph, with the path vertices included in $S$. If a second residual is taken inside the first, its deleted vertices lie outside the first deletion set: the two sets are disjoint when flattened back to $V(G)$. The selected-edge map is a bijection, whereas deletion of an unused terminal is only an injection, as in Lemmas~\ref{lem:residual} and~\ref{lem:terminal-free}.

\subsection{Weighted leaf reductions}\label{app:stability-leaf}

\begin{theorem}[Weighted leaf strictness]\label{thm:weighted-leaf}
Let $G$ be a finite $C_3,C_4$-free graph satisfying~\eqref{eq:weighted-IH}. If $G$ contains a leaf, then $m(G)<\Phi(G)$.
\end{theorem}
\begin{proof}
The weighted local-slack lemma in Appendix~\ref{app:initial-leaves} treats a noncubic leaf support, a cubic support with two leaves, and adjacent cubic leaf supports. Otherwise a leaf has a unique cubic support. If one of its other neighbors has degree two, Appendix~\ref{app:low-arm} gives a strict bound by its closed- and open-continuation covers. If both have degree at least three, Appendix~\ref{app:two-witness} supplies the two residual witnesses and the strict correction.

These reductions use~\eqref{eq:weighted-IH} only on proper induced subgraphs of the original $G$. In particular, a residual of a residual is flattened to an original-vertex deletion before the induction hypothesis is applied. The detailed covers and the exact coefficient bounds are proved in the cited appendices.
\end{proof}

An isolated vertex also gives $m(G)\le t\Phi(G)<\Phi(G)$ by~\eqref{eq:stability-transfer}.

\subsection{Weighted ear reduction and completion}

Assume now that $G$ is nonempty and has minimum degree at least two. The ear of Lemma~\ref{lem:ear} has $\ell=k+3$ internal vertices and terminal degrees $d,e\ge2$. The weighted six-term cover in Lemma~\ref{lem:six-term} gives
\begin{equation}\label{eq:stability-ear-F}
 m(G)\le\Phi(G)F_\ell(t;d,e),
\end{equation}
where $F_\ell$ is the polynomial in~\eqref{eq:Fl}. Terms with zero multiplicity are omitted; the bound uses powers $t^{L_i}$ directly, so it does not rely on subtracting a charge exceeding $n$.

For $d,e\ge3$, the three specialized short-ear covers in Appendix~\ref{app:short-ears} give coefficients $2t^4+2t^6+t^7$, $3t^4$, and $3t^4+3t^9$ for $\ell=3,4,5$, respectively, all less than one. For $\ell=6$, the joint coefficient is nonincreasing in either terminal degree from degree five onward, because $4t<3$; it suffices to check the nine pairs in $\{3,4,5\}^2$.

For the remaining ear lengths, define
\[
 T(x,y)=\max\{xt^3+yt^4,\ xt^4+2yt^5,\ xt^5+3yt^6\},
\]
\[
\begin{aligned}
 B_\ell&=t^\ell\bigl[A_{\ell-3}t^4+2T(A_{\ell-3},A_{\ell-2})+A_{\ell-1}t^2\bigr],\\
 D_\ell&=t^\ell\bigl[(A_{\ell-3}+A_{\ell-1})t^2+T(2A_{\ell-3},A_{\ell-2})\bigr],\\
 I_\ell&=t^{\ell+2}\bigl(3A_{\ell-3}+A_{\ell-1}\bigr).
\end{aligned}
\]
For $x,y\ge0$ and every $r\ge3$, $xt^r+(r-2)yt^{r+1}\le T(x,y)$: the cases $r=3,4,5$ are the three displayed forms, and for $r\ge5$ both terms are nonincreasing because $(r-1)t\le r-2$ follows from $4t<3$. In~\eqref{eq:Fl}, when $d,e\ge3$ the cross term satisfies $t^{d+e-2}\le t^4$, and the two terminal terms are bounded by $T(A_{\ell-3},A_{\ell-2})$. This gives $F_\ell(t;d,e)\le B_\ell$. Setting one terminal degree to two instead yields $F_\ell(t;d,2)\le D_\ell$ for $d\ge3$; the reversed mixed case is symmetric. If $d=e=2$, the coefficient is exactly $I_\ell$.

The recurrence~\eqref{eq:path-rec} and subadditivity of $T$ imply, for $X\in\{B,D,I\}$ and $\ell\ge12$,
\[
 X_\ell\le t^3X_{\ell-3}+t^4X_{\ell-4}+t^5X_{\ell-5}.
\]
Exact rational evaluation gives $F_6(t;d,e)<9999/10000$ for the nine clamped pairs, $B_7,\ldots,B_{11}<9999/10000$, $D_3,\ldots,D_{11}<9999/10000$, and $I_4,\ldots,I_{11}<9999/10000$. Since $t^3+t^4+t^5<1$, induction gives strictness for every remaining length. The case $\ell=3,d=e=2$ is not estimated by $5t^5$: its five vertices form a separated $C_5$, handled exactly by component neutrality.

Fix $1\le z\le z_0$ and use strong induction on $n$. Every induced subgraph inherits the outer-face embedding: after deleting vertices and edges, the old unbounded face lies in the new unbounded face, whose closure therefore still contains every retained vertex. The $C_3,C_4$ exclusions are hereditary as well, so induction supplies $m(H)\le\Phi(H)$ for every proper induced subgraph $H$ of $G$, including every nested residual. The null graph has equality. An isolated vertex or a leaf is strict by the weighted leaf reductions, and a graph of minimum degree at least two is strict unless it has a separated $C_5$; in the latter case delete that component and apply induction with exact neutrality. This proves $m(G)\le\Phi(G)$.

Take $z=z_0$. For the equality statement, $\tau(G)=0$ means precisely that $G$ is a disjoint union of five-cycles, for which equality holds. If $\tau(G)>0$, equality in the upper bound would give
\[
 m(G)^5\,10001^{5\tau(G)}=5^n\,10000^{5\tau(G)}.
\]
The left side is divisible by $73$, because $10001=73\cdot137$, while the right side is not. Thus no positive-defect graph attains equality. This completes the proof of Theorem~\ref{thm:stability}.

\subsection{Unweighted specialization}\label{subsec:leaf-init}

At $z=1$, $\Phi(J)=\alpha^{|V(J)|}$ and~\eqref{eq:weighted-IH} becomes the usual unweighted proper-induced-subgraph hypothesis. Lemma~\ref{lem:weighted-local-slack} and Theorem~\ref{thm:weighted-leaf} therefore give the corresponding $99/100$ local slack and hereditary leaf strictness directly, without a separate unweighted case analysis.

\section{Consequences and Related Work}

\begin{corollary}[Connected exponential growth]\label{cor:connected-growth}
For $n \ge 1$, let $c_n$ be the maximum of $m(G)$ over connected $n$-vertex outerplanar graphs containing neither $C_3$ nor $C_4$ as a subgraph. Then
\[
  \lim_{n\to\infty} c_n^{1/n}=5^{1/5}.
\]
\end{corollary}

\begin{proof}
Theorem~\ref{thm:main} gives $c_n \le 5^{n/5}$. For $n\ge6$, write $n=5k+1+r$ with $k\ge1$ and $0\le r\le4$. Take $k$ disjoint five-cycles, join one chosen vertex of each cycle to a new hub by a bridge, and attach $r$ leaves to the hub. The resulting graph is connected and outerplanar, and its only cycles are the chosen five-cycles.

Select one edge from each five-cycle, with at least one selected edge incident to its chosen vertex. The selected edges form an induced matching. Every unselected cycle edge conflicts with the selected edge on its cycle; every bridge and hub-leaf edge conflicts with the selected edge incident to a chosen vertex. Hence the matching is maximal. There are $5^k-3^k$ such choices, so
\[
  5^k-3^k \le c_n \le 5^{n/5}.
\]
Taking $n$th roots and letting $n\to\infty$ proves the result.
\end{proof}

\subsection{Comparison with earlier bounds}\label{sec:related}

For triangle-free graphs, Basavaraju et al.~\cite{Basavaraju2016} proved $m(G)\le3^{n/3}$, attained by disjoint unions of $K_{3,3}$. For $K_5$-free and $K_4$-free graphs, respectively, the bounds $6^{n/4}$ and $8^{n/5}$ are attained by unions of $K_4$ and of five-vertex wheels~\cite{Basavaraju2024}. Yuan et al.~\cite{Yuan2025} give sharp connected-graph bounds without the present girth and outerplanarity restrictions. Rosenfeld~\cite{Rosenfeld2019} gives $13^{n/9}$ for pathwidth at most one and $5^{n/4}$ for pathwidth at most two; these assumptions do not cover all outerplanar graphs.

Maximal induced matchings of $G$ are maximal independent sets of $L(G)^2$, whose order is $|E(G)|$. Kahn and Park~\cite{KahnPark2020} prove stability for maximal independent-set counts relative to induced triangle matchings, or induced matchings in the triangle-free case; Palmer and Patk\'os~\cite{PalmerPatkos2023} give further exact bounds in those settings. These hypotheses and defect parameters concern the conflict graph rather than vertex deletion in $G$. For example, $L(kC_5)^2=kK_5$, which is not triangle-free. Thus these statements do not directly give~\eqref{eq:stability}. The present assumptions exclude $C_3,C_4$ as ordinary subgraphs; we do not assert an extension to all planar graphs or to graphs forbidding only induced short cycles.

\section{Formal Verification and Data Availability}

The exact integer form of Theorem~\ref{thm:stability}, its general lower bound, and weighted equality characterization were checked in Lean~4.35.0 against Mathlib revision
\begin{center}
\texttt{56a005855ea17e0b0958f73ec801ae140b0a1679}.
\end{center}
A clean project build compiled 672 modules from an initially empty output directory, reusing previously compiled pinned third-party dependencies. The final theorem's axiom audit reports only Lean's standard \texttt{propext}, \texttt{Classical.choice}, and \texttt{Quot.sound}. The entropy-rate corollary is derived conventionally above, not claimed as a separately checked limit theorem.

The formal graph hypothesis is a finite simple-arc embedding in which every vertex belongs to the closure of a common unbounded complementary face. Under triangle-freeness, the development explicitly proves its equivalence to the noncrossing circular-order model used by the ear argument. It does not formalize equivalence with every minor-based or textbook convention for outerplanarity. The conventional proof is not a line-by-line transcription of the Lean proof and remains subject to mathematical review.

No external datasets were generated or analyzed. The Lean source files and verification evidence are maintained privately; a copy is prepared for confidential review but has not been made available to reviewers or released publicly.

\paragraph{AI assistance.}
Generative AI assisted Lean formalization and language editing.

\appendix

\section{Topology and the Degree-Two Ear}\label{app:topology}

\subsection{Classical topological prerequisites}

A finite plane graph embedding realizes $G$ by an injective map from $V(G)$ to $\mathbb{R}^2$ and continuous injective simple arcs for the edges, whose interiors avoid all vertices and are pairwise disjoint. Its image $K \subset \mathbb{R}^2$ is compact. A \emph{face} is a connected component of $\mathbb{R}^2 \setminus K$. An \emph{outer-face embedding} specifies an unbounded face $U$ such that every vertex point lies in the closure $\overline{U}$.

We recall two classical results from planar topology; see Diestel~\cite[Ch.~4]{Diestel2017}. A finite plane drawing by simple arcs is homeomorphic to a polygonal drawing, indeed to a straight-line drawing~\cite[Sec.~1]{Schaefer2021}, so these polygonal statements apply to the present arc model:
\begin{itemize}
  \item \textbf{Jordan Curve Theorem}~\cite[Ch.~9]{McCleary2006}: Every simple closed curve in $\mathbb{R}^2$ has exactly two complementary components---one bounded and one unbounded---and is the frontier of each.
  \item \textbf{Facial-Boundary Cycle Lemma}~\cite[Prop.~4.2.6]{Diestel2017}: In a finite $2$-connected plane graph of order at least three, the boundary of every face is a simple cycle. In particular, if every vertex lies on the boundary of a face $U$, then the boundary cycle of $U$ is a Hamiltonian cycle.
\end{itemize}

\subsection{Proof of Proposition~\ref{prop:order} (plane-to-order correspondence)}

\begin{proof}[Proof of Proposition~\ref{prop:order}]
The converse is immediate: given a noncrossing circular order of $V(G)$, placing the vertices in that cyclic order on the unit circle and drawing each edge as a straight-line chord produces a plane outer-face embedding whose unbounded face contains the exterior of the circle.

For the forward direction, we proceed by induction on $|V(G)|$. If $|V(G)| \le 2$, any ordering is trivially noncrossing. Suppose $|V(G)| \ge 3$ and $G$ has a plane outer-face embedding with unbounded face $U$:
\begin{itemize}
  \item \emph{Disconnected graph.} Partition $V(G)$ into nonempty unions of connected components $A$ and $B$. Deleting a subset of edges and vertices enlarges the unbounded complementary component, so $G[A]$ and $G[B]$ inherit plane outer-face embeddings. By induction, both admit noncrossing circular orders. Placing the two vertex sets in disjoint consecutive intervals on the circle yields a noncrossing circular order for $G$, as no edge crosses between $A$ and $B$.
  \item \emph{Tree.} Delete any leaf $v$ with neighbor $w$, obtain a noncrossing order of $G - v$ by induction, and insert $v$ immediately adjacent to $w$. The edge $vw$ cannot alternate with any edge of $G - v$.
  \item \emph{Graph with a cut vertex $v$.} Partition the components of $G - v$ into nonempty sets $A$ and $B$. By induction, $G[A \cup \{v\}]$ and $G[B \cup \{v\}]$ admit noncrossing circular orders. Rotate them so that $v$ lies at their junction and place $A$ and $B$ in disjoint consecutive intervals. No edge joins $A$ to $B$, and edges incident with $v$ share an endpoint and thus cannot form an alternating pair of four distinct vertices.
  \item \emph{$2$-connected graph.} By the Facial-Boundary Cycle Lemma, the boundary of $U$ is a simple cycle $C$ containing every vertex of $G$. Index $V(G)$ in cyclic order along $C$. Let $U_C$ be the unbounded component of $\mathbb{R}^2 \setminus C$. The connected, unbounded set $U$ lies in $U_C$; since its frontier is $C$, it is both open and relatively closed in the connected set $U_C$, so $U=U_C$. Thus every edge not on $C$ has its interior in the bounded component of $\mathbb{R}^2 \setminus C$. Suppose two such edges have alternating endpoints $a,b,c,d$ on $C$, and split $C$ into its two $a$--$c$ arcs. After the finite-drawing straightening noted above, the crosscut property~\cite[Lem.~4.1.2(ii)]{Diestel2017}, applied to these arcs and the edge $ac$, forces the edge $bd$ to meet the interior of $ac$, a contradiction. Hence the cyclic order along $C$ is noncrossing. \qedhere
\end{itemize}
\end{proof}

\subsection{Proof of Lemma~\ref{lem:ear} (existence of a degree-two ear)}

\begin{proof}[Proof of Lemma~\ref{lem:ear}]
Fix a noncrossing circular order $v_0, v_1, \dots, v_{n-1}$ of $V(G)$. Call an edge $v_i v_j \in E(G)$ ($i < j$) an \emph{open edge} if $j - i \ge 2$. At least one open edge exists: otherwise every edge would join consecutive vertices in the linear order $v_0, \dots, v_{n-1}$, forcing $\deg_G(v_0) \le 1$ and contradicting $\delta(G) \ge 2$.

Choose an open edge $v_i v_j$ minimizing the span $j - i$, and let $v_t$ be any vertex with $i < t < j$.
\begin{enumerate}
  \item If $v_t$ were adjacent to some $v_h$ with $h < i$ or $h > j$, then the endpoints of $v_h v_t$ and $v_i v_j$ would alternate ($h < i < t < j$ or $i < t < j < h$), contradicting the noncrossing property.
  \item If $v_t$ were adjacent to some $v_h$ with $i \le h < t - 1$, then $v_h v_t$ would be an open edge of span $t - h < j - i$, contradicting the minimality of $v_i v_j$. Symmetrically, no $v_h$ with $t + 1 < h \le j$ can be adjacent to $v_t$.
  \item Hence $N_G(v_t) \subseteq \{v_{t-1}, v_{t+1}\}$. Since $\delta(G) \ge 2$, equality holds:
  \[
    N_G(v_t) = \{v_{t-1}, v_{t+1}\} \qquad (i < t < j).
  \]
\end{enumerate}
Together with the closing edge $v_i v_j$, the consecutive edges form a simple cycle of length $j - i + 1$. Because $G$ contains neither $C_3$ nor $C_4$, we have $j - i + 1 \ge 5$. Setting $k = j - i - 4 \ge 0$ and $c_r = v_{i+r}$ for $0 \le r \le k + 4$ gives the desired ear.
\end{proof}

\section{Path Recurrence and Ear-Charge Verification}\label{app:ear-charges}

\subsection{First-three-edge partition for paths}

Let $P_r$ be the path with $r$ edges $e_0,e_1,\dots,e_{r-1}$ and set $A_r=m(P_r)$. For $r\ge5$, the three edges $e_0,e_1,e_2$ are pairwise incompatible, so any $M\in\cM(P_r)$ contains at most one of them. If $M$ contained none, every edge in $M$ would have index at least $3$ and thus be compatible with $e_0$, contradicting maximality. Hence $\cM(P_r)$ partitions into the three disjoint families selecting $e_0$, $e_1$, or $e_2$.

Applying Lemma~\ref{lem:residual}:
\begin{itemize}
  \item selecting $e_0$ leaves a path with $r-3$ edges;
  \item selecting $e_1$ leaves a path with $r-4$ edges;
  \item selecting $e_2$ leaves an isolated endpoint together with a path of $r-5$ edges, whose matching count equals $A_{r-5}$ by Lemma~\ref{lem:components}.
\end{itemize}
Therefore $A_r=A_{r-3}+A_{r-4}+A_{r-5}$ for all $r\ge5$. Direct enumeration gives $A_0=A_1=1$, $A_2=2$, and $A_3=A_4=3$, yielding
\[
  (A_0, A_1, \dots, A_{10}) = (1, 1, 2, 3, 3, 4, 6, 8, 10, 13, 18).
\]

\subsection{Feasibility of active original-vertex charges}

In Lemma~\ref{lem:six-term}, the six vertex charges are
\[
  L_0 = k+1+d+e, \quad L_1 = k+3+d, \quad L_2 = k+3+e, \quad
  L_3 = k+4+d, \quad L_4 = k+4+e, \quad L_5 = k+5.
\]
We record explicitly why every charge with a nonzero coefficient satisfies $L_i\le n$, so that the corresponding outside residual has nonnegative order.

As shown in the proof of Lemma~\ref{lem:six-term}, the sets $D = \{c_0, \dots, c_{k+4}\}$, $X_u = N_G(u) \setminus D$, and $X_v = N_G(v) \setminus D$ are pairwise disjoint subsets of $V(G)$ of sizes $k+5$, $d-2$, and $e-2$, respectively. Hence $L_0 = |D| + |X_u| + |X_v| \le n$, $L_5 = |D| \le n$, and since $d, e \ge 2$, we have $L_1 = L_0 - (e-2) \le n$ and $L_2 = L_0 - (d-2) \le n$.

For $L_3$, suppose $d > 2$ (when $d = 2$ the coefficient $d - 2$ vanishes). If $e \ge 3$, then $L_3 = k + 4 + d \le k + 1 + d + e = L_0 \le n$. In the borderline case $d > 2$ and $e = 2$, choose $x \in X_u$; since $\delta(G) \ge 2$, $x$ has a neighbor $y \ne u$. Then $y$ cannot be an internal ear vertex (each has only its two ear neighbors), $y \ne v$ (otherwise $uvx$ is a triangle), and $y \notin X_u$ (otherwise $uxy$ is a triangle). Since $X_v = \emptyset$, we have $y \notin D \cup X_u \cup X_v$, so $n \ge L_0 + 1 = (k + 1 + d + 2) + 1 = L_3$. The proof of $L_4 \le n$ for $e > 2$ is symmetric.

\section{Short Ears and Exact Ear-Coefficient Certificates}\label{app:short-ears}

Fix $1\le z\le z_0$ and assume~\eqref{eq:weighted-IH}. We use $\Phi$ and the rational $t$ from Section~\ref{app:stability}; all losses below refer to vertices of the original graph.

\subsection{Forced-local-edge sublemma}

\begin{lemma}[Forced-local-edge sublemma]\label{lem:forced-edge}
Suppose $b$--$c$--$d$--$v$ is a three-edge path in $G$ with $N_G(c) = \{b, d\}$ and $N_G(d) = \{c, v\}$. If $M \in \cM(G)$ contains no edge incident with $b$ or $v$, then $cd \in M$.
\end{lemma}

\begin{proof}
Suppose $cd \notin M$. By maximality, some edge $f \in M$ is incompatible with $cd$, so $f$ must have an endpoint in $N_G[c] \cup N_G[d] = \{b, c, d, v\}$. Since no edge of $M$ touches $b$ or $v$, $f$ must be incident with $c$ or $d$ without touching $b$ or $v$. The only edges incident with $c$ or $d$ are $bc$, $cd$, and $dv$, forcing $f = cd$, a contradiction.
\end{proof}

\subsection{Five-cycle ear (\texorpdfstring{$\ell = 3$}{l = 3}, \texorpdfstring{$d, e \ge 3$}{d, e >= 3})}

Let $u, a, b, c, v$ be five distinct vertices forming a $5$-cycle $u$--$a$--$b$--$c$--$v$--$u$ with $N_G(a) = \{u, b\}$, $N_G(b) = \{a, c\}$, $N_G(c) = \{b, v\}$, and $\deg_G(u), \deg_G(v) \ge 3$ in a triangle-free graph $G$.

\begin{lemma}\label{lem:ear5-cover}
Every $M \in \cM(G)$ selects at least one of the five edges $ab, bc, ua, cv, uv$.
\end{lemma}

\begin{proof}
Suppose none of these five edges lies in $M$. By maximality, some $f \in M$ is incompatible with $ab$. Because $N_G[a] \cup N_G[b] = \{u, a, b, c\}$, any blocker of $ab$ is one of $ua, ab, bc, cv$ or else is incident with $u$. Hence $f = ux$ for some $x \notin \{a, v\}$. Since $u$ is adjacent to both $a$ and $v$, no other edge of $M$ can touch $a$ or $v$, and $ux$ itself touches neither. Applying Lemma~\ref{lem:forced-edge} to $a$--$b$--$c$--$v$ forces $bc \in M$, a contradiction.
\end{proof}

Choose external neighbors $x \in N_G(u) \setminus \{a, v\}$ and $y \in N_G(v) \setminus \{u, c\}$. Neither belongs to $\{u, a, b, c, v\}$ (by the internal degree-two condition), and $x \ne y$ (otherwise $uvx$ is a triangle); thus $n \ge 7$. Table~\ref{tab:ear5} summarizes the resulting charges via Lemmas~\ref{lem:components} and~\ref{lem:residual}.

\begin{table}[!htbp]
\centering
\caption{Vertex charges for the five-cycle ear cover ($\ell = 3$, $d, e \ge 3$).}
\label{tab:ear5}
\begin{tabularx}{\linewidth}{lXcc}
\toprule
Selected edge & Deleted vertices and isolated residual vertices & Vertices lost & Bound \\
\midrule
$ab$ & $N[a] \cup N[b] = \{u, a, b, c\}$ & $4$ & $\Phi(G)t^4$ \\
$bc$ & $N[b] \cup N[c] = \{a, b, c, v\}$ & $4$ & $\Phi(G)t^4$ \\
$ua$ & $u, a, b, v, x$ deleted; $c$ becomes isolated in $G_{ua}$ & $6$ & $\Phi(G)t^6$ \\
$cv$ & Symmetric to $ua$, with external $y \in N(v)$ & $6$ & $\Phi(G)t^6$ \\
$uv$ & $u, v, a, c, x, y$ deleted; $b$ becomes isolated in $G_{uv}$ & $7$ & $\Phi(G)t^7$ \\
\bottomrule
\end{tabularx}
\end{table}

The union bound and~\eqref{eq:stability-transfer} give
\[
 m(G)\le\Phi(G)(2t^4+2t^6+t^7)<\Phi(G),
\]
where the final comparison is certified exactly in Table~\ref{tab:ear-cases}.

\subsection{Six-cycle ear (\texorpdfstring{$\ell = 4$}{l = 4})}

Let $u, a, b, c, d, v$ form a $6$-cycle $u$--$a$--$b$--$c$--$d$--$v$--$u$ with internal vertices $a, b, c, d$ of degree two in $G$.

\begin{lemma}\label{lem:ear6-cover}
Every $M \in \cM(G)$ contains at least one of $ab, bc, cd$.
\end{lemma}

\begin{proof}
Suppose $ab, bc, cd \notin M$. Any blocker of $bc$ must lie in $\{ua, ab, bc, cd, dv\}$, leaving only $ua$ or $dv$. If $ua \in M$, then no edge of $M$ touches $b$ or $v$, so Lemma~\ref{lem:forced-edge} on $b$--$c$--$d$--$v$ forces $cd \in M$, a contradiction. Symmetrically, $dv \in M$ forces $ab \in M$.
\end{proof}

Each of $ab,bc,cd$ has closed-neighborhood union of size four ($\{u,a,b,c\}$, $\{a,b,c,d\}$, $\{b,c,d,v\}$), so Lemma~\ref{lem:residual} and~\eqref{eq:stability-transfer} give $m(G)\le3\Phi(G)t^4<\Phi(G)$; see Table~\ref{tab:ear-cases}.

\subsection{Seven-cycle ear (\texorpdfstring{$\ell = 5$}{l = 5})}

Let $u, a, b, c, d, e, v$ form a $7$-cycle $u$--$a$--$b$--$c$--$d$--$e$--$v$--$u$ with internal vertices $a, b, c, d, e$ of degree two in $G$.

\begin{lemma}\label{lem:ear7-cover}
Every $M \in \cM(G)$ contains at least one of $ab, bc, cd, de$.
\end{lemma}

\begin{proof}
Suppose all four edges are omitted. Blocking $bc$ forces $ua \in M$ (the only other edge incident with $a$). Compatibility with $ua$ forbids any edge of $M$ touching $b$ or $v$, and hence also forbids any edge touching $e$ (as $de \notin M$ and $ev$ touches $v$). Applying Lemma~\ref{lem:forced-edge} to $b$--$c$--$d$--$e$ forces $cd \in M$, a contradiction.
\end{proof}

Define $F_i = \{M \in \cM(G) : f_i \in M\}$ for $(f_1, f_2, f_3, f_4) = (ab, bc, cd, de)$. By Lemma~\ref{lem:ear7-cover},
\[
  \cM(G) \subseteq F_1 \cup F_2 \cup F_3 \cup (F_4 \setminus F_1).
\]
As in the six-cycle case, $|F_1|+|F_2|+|F_3|\le3\Phi(G)t^4$. For $F_4\setminus F_1$, selecting $de$ removes $\{c,d,e,v\}$, leaving $H=G-\{c,d,e,v\}$. In $H$, $N_H(b)=\{a\}$ and $N_H(a)=\{b,u\}$. Put $r=\deg_H(u)\ge1$. The selected-edge bijection identifies $F_4\setminus F_1$ with the maximal matchings of $H$ avoiding $ab$.

\begin{lemma}[Avoiding a leaf edge with degree-two support]\label{lem:avoid-deg2-leaf}
Let $J$ be a finite simple graph for which $m(J[S])\le\Phi(J[S])$ for every proper $S\subsetneq V(J)$. Suppose $p$ is a leaf with unique neighbor $x$, $N_J(x)=\{p,w\}$, and $\delta=\deg_J(w)\ge1$. Then
\[
 \bigl|\{M\in\cM(J):px\notin M\}\bigr|
 \le\delta\,\Phi(J)t^{\delta+2}.
\]
\end{lemma}
\begin{proof}
If $p=w$, then $px$ is an isolated edge and the avoiding family is empty. Otherwise a maximal matching avoiding $px$ must select an edge $wa$. Its residual deletes $N_J[w]$, of size $\delta+1$, and also deletes $p$ when $a=x$ or leaves $p$ isolated when $a\ne x$. Thus at least $\delta+2$ vertices are removed. The selected-edge bijection, deletion of the isolated survivor when needed, and the proper-subgraph hypothesis give at most $\Phi(J)t^{\delta+2}$ for each of the $\delta$ choices.
\end{proof}

Every proper induced subgraph of $H$ is a proper induced subgraph of the original $G$. Applying the lemma in $H$ and transferring its four-vertex original deletion gives
\[
 |F_4\setminus F_1|\le r\Phi(H)t^{r+2}
 \le r\Phi(G)t^{r+6}.
\]
Since $rt^{r+2}\le3t^5$ for $r\ge1$, the total coefficient is at most $3t^4+3t^9<1$, as certified in Table~\ref{tab:ear-cases}. The inner and outer deletion sets are disjoint original-vertex sets.

\subsection{Exact weighted ear-coefficient certificates}

We give a finite certificate for the numerical assertions in Section~\ref{app:stability}. Use $t=290029/400000$, the initial path values in~\eqref{eq:path-rec}, and the polynomials $F_\ell,B_\ell,D_\ell,I_\ell$ defined there. For $\ell=6$ and $d,e\ge5$, the term $(d-2)t^{d+1}$ is nonincreasing in $d$, because $(d-1)t\le d-2$ follows from $4t<3$; the remaining $d$-dependent terms decrease. The same holds in $e$. Thus the nine pairs in $\{3,4,5\}^2$ suffice, or six by symmetry.

The finite list consists of the three short-ear coefficients, those six values of $F_6$, the five values $B_7,\ldots,B_{11}$, the nine values $D_3,\ldots,D_{11}$, and the eight values $I_4,\ldots,I_{11}$. Direct substitution of the rational $t$ into these 31 expressions gives the exact comparison
\[
 \max(\text{the 31 values})=F_6(t;3,3)
 =9t^{10}+6t^9+4t^8<\frac{9994}{10000}<1.
\]
This comparison uses integer arithmetic after multiplying by a common power of $400000$; the three short-ear expressions are $2t^4+2t^6+t^7$, $3t^4$, and $3t^4+3t^9$.

\paragraph{Exact weighted ear coefficients.}
Write $S_3,S_4,S_5$ for the three short-ear expressions above, in order, and $F_{6;d,e}=F_6(t;d,e)$. The majorants $B_\ell,D_\ell,I_\ell$ are defined in Section~\ref{app:stability}.
Let $E_i$ be the coefficient indexed by $i$ in the table.  Each displayed integer is $U_i=\lfloor10^6 E_i\rfloor+1$, so $E_i<U_i/10^6$ holds even when $10^6E_i$ is an integer.  The six $F_6$ entries are the symmetric representatives of the nine pairs in $\{3,4,5\}^2$.
\par
\begin{table}[htbp]
\centering\small
\caption{Exact rational upper bounds for the 31 symmetric weighted ear cases.}
\label{tab:ear-cases}
\begin{tabular}{rcr@{\qquad}rcr}
$i$ & coefficient & $U_i$ & $i$ & coefficient & $U_i$\\\hline
1 & $S_3$ & 948759 & 17 & $D_{5}$ & 998535 \\
2 & $S_4$ & 829177 & 18 & $D_{6}$ & 987576 \\
3 & $S_5$ & 995348 & 19 & $D_{7}$ & 855965 \\
4 & $F_{6;3,3}$ & 999369 & 20 & $D_{8}$ & 841592 \\
5 & $F_{6;3,4}$ & 974796 & 21 & $D_{9}$ & 841772 \\
6 & $F_{6;3,5}$ & 932960 & 22 & $D_{10}$ & 799356 \\
7 & $F_{6;4,4}$ & 959329 & 23 & $D_{11}$ & 755305 \\
8 & $F_{6;4,5}$ & 924097 & 24 & $I_{4}$ & 871847 \\
9 & $F_{6;5,5}$ & 893652 & 25 & $I_{5}$ & 948228 \\
10 & $B_{7}$ & 932254 & 26 & $I_{6}$ & 993105 \\
11 & $B_{8}$ & 942094 & 27 & $I_{7}$ & 830853 \\
12 & $B_{9}$ & 921987 & 28 & $I_{8}$ & 803239 \\
13 & $B_{10}$ & 862842 & 29 & $I_{9}$ & 815369 \\
14 & $B_{11}$ & 820492 & 30 & $I_{10}$ & 781231 \\
15 & $D_{3}$ & 997188 & 31 & $I_{11}$ & 734852 \\
16 & $D_{4}$ & 955577 &  & &  \\
\end{tabular}
\end{table}
\par

For the infinite tails, $T$ is subadditive because it is the maximum of three linear forms. Substituting the recurrence~\eqref{eq:path-rec} into the definitions of $B_\ell,D_\ell,I_\ell$ therefore gives
\[
 X_\ell\le t^3X_{\ell-3}+t^4X_{\ell-4}+t^5X_{\ell-5}
 \quad(\ell\ge12,\;X\in\{B,D,I\}).
\]
Since $t^3+t^4+t^5<1$, the displayed finite bases imply all the required strict inequalities. The pentagon case $I_3$ is handled by exact component neutrality, not by replacing $q$ with $t$.

\section{Weighted Local Slack and Adjacent Cubic Supports}\label{app:initial-leaves}

Throughout Appendices~\ref{app:initial-leaves}--\ref{app:two-witness}, fix $1\le z\le z_0$ and use $\Phi$ and $t$ from Section~\ref{app:stability}. Unless stated otherwise, $G$ is a finite simple $C_3,C_4$-free graph satisfying the proper-induced-subgraph hypothesis~\eqref{eq:weighted-IH}. Each displayed loss counts distinct vertices of the original graph, including residual isolates that are subsequently removed. The bound associated with a loss $h$ is $\Phi(G)t^h$ by~\eqref{eq:stability-transfer}; it is applied only to a proper original-vertex residual.

\begin{lemma}[Weighted local slack]\label{lem:weighted-local-slack}
Let $J$ be a finite simple $C_3,C_4$-free graph such that $m(J[S])\le\Phi(J[S])$ for every proper subset $S\subsetneq V(J)$. If $J$ has an isolated vertex, a leaf with support of degree $1$, $2$, or at least $4$, a cubic support with two leaf neighbors, or adjacent cubic leaf supports, then
\[
 m(J)<\frac{99}{100}\Phi(J).
\]
\end{lemma}
\begin{proof}
We give the covers and their original-vertex losses. All their residuals are proper induced subgraphs of $J$; empty residuals are allowed.

If $p$ is isolated, deleting it preserves $m$ and gives coefficient at most $t$. If $p$ is a leaf with support $v$ of degree one, $pv$ is an isolated $K_2$, every maximal matching selects it, and deleting both vertices gives coefficient $t^2$.

Suppose $N(v)=\{p,w\}$ and $r=\deg(w)\ge1$. Every maximal matching selects $pv$ or an edge $wa$: otherwise $pv$ could be added. Selecting $pv$ deletes $p,v,w$. Selecting $wa$ deletes $N[w]$ and either deletes $p$ as well or leaves it isolated; this loses at least $r+2$ vertices. The union bound gives coefficient $t^3+rt^{r+2}$.

If $\deg(v)\ge4$, the selected-$pv$ residual deletes $N[v]$, at least five vertices. A matching omitting $pv$ has no edge incident with $p$ and injects into $\cM(J-p)$. Its coefficient is at most $t+t^5$.

Finally, suppose $N(v)=\{p_1,p_2,w\}$ with two leaves $p_1,p_2$, and write $r=\deg(w)\ge1$. A maximal matching selects one of $p_1v,p_2v$ or an edge at $w$. Each selected leaf edge loses the four vertices $p_1,p_2,v,w$; an edge at $w$ deletes $N[w]$ and deletes or isolates both leaves, losing at least $r+3$ vertices. The coefficient is at most $2t^4+rt^{r+3}$.

For $r\ge1$, $rt^{r+2}\le3t^5$ and $rt^{r+3}\le3t^6$: check $r=1,2$, using $t\ge2/3$, and then use the decreasing ratio $(r+1)t/r\le4t/3<1$ from $r=3$. The exact bounds for these cases are in Table~\ref{tab:slack-margins}. It remains to treat adjacent cubic supports.

Let $v,w$ be adjacent cubic supports of distinct leaves $p_1,p_2$, with
\[
 N(v)=\{p_1,u,w\},\qquad N(w)=\{p_2,v,b\},\qquad k=\deg(u),\quad j=\deg(b).
\]
The six displayed vertices are distinct: in particular $u\ne b$ by triangle-freeness. If $k=1$ or $j=1$, one support has two leaves and the preceding case applies. Assume $k,j\ge2$.

Every maximal matching selects one of $p_1v,vu,vw,wp_2,wb$, or selects both an external edge $ux$ with $x\ne v$ and an external edge $by$ with $y\ne w$: if all five center edges are omitted, blocking the two leaf edges forces the two external edges. For the center edges, the losses are respectively
\[
 5,\quad k+4,\quad 6,\quad 5,\quad j+4.
\]
For instance, selecting $vu$ deletes $N[v]\cup N[u]$, of size $k+3$ by triangle-freeness, and isolates $p_2$; the other assertions follow similarly. For a selected compatible pair $ux,by$, applying Lemma~\ref{lem:residual} twice gives a bijection with $\cM(J-S)$, where $S=N[u]\cup N[x]\cup N[b]\cup N[y]$ is taken in the original graph $J$.

First let $k,j\ge3$. The vertices $u,b$ are nonadjacent, for otherwise $vubwv$ is a four-cycle, and $|N[u]\cap N[b]|\le1$, for two common neighbors would form a four-cycle. Both pendant leaves lie outside $N[u]\cup N[b]$ and are deleted or isolated after $v,w$ are deleted. A compatible pair therefore loses at least $k+j+3$ vertices. Summing over at most $(k-1)(j-1)$ pairs gives coefficient
\[
 C_{k,j}=2t^5+t^6+t^{k+4}+t^{j+4}+(k-1)(j-1)t^{k+j+3}.
\]
For $r\ge3$, $(r-1)t^{r-1}\le3t^3$: compare $r=3,4$ using $t\ge2/3$, and then use $4t/3<1$. Put $U_{k,j}=t^{k+4}[1+(k-1)(j-1)t^{j-1}]$. Its consecutive difference is
\[
 U_{k+1,j}-U_{k,j}
 =t^{k+4}\bigl[(t-1)+(1-k(1-t))(j-1)t^{j-1}\bigr].
\]
For $k\ge4$ the bracket is negative because $4t<3$; at $k=3$ it is at most $(t-1)+(3t-2)3t^3<0$. By symmetry the maximum is at $k=j=3$, so
\[
 C_{k,j}\le 2t^5+t^6+2t^7+4t^9<\frac{99}{100}.
\]

Now let $k=2$ and write $N(u)=\{v,x\}$; interchange the arms if necessary. The center losses are $5,6,6,5,j+4$. For a compatible pair $ux,by$, the residual deletes $N[b]$ and the distinct original vertices $v,u,x$, and deletes or isolates $p_1,p_2$. These five vertices lie outside $N[b]$: the leaves have their prescribed unique neighbors; $vb$ would form a triangle; $ub$ would form a four-cycle; and compatibility of $ux$ with $by$ rules out $x=b$ or $xb\in E(G)$. Thus the pair loses at least $j+6$ vertices. The coefficient is at most
\[
 2t^5+2t^6+t^{j+4}\bigl(1+(j-1)t^2\bigr)
 \le 2t^5+3t^6+t^8<\frac{99}{100}.
\]
The $j$-dependent term decreases for $j\ge2$, since its consecutive difference is at most $t^{j+4}[(t-1)+(2t-1)t^2]<0$. The exact boundary and coefficient comparisons appear in Tables~\ref{tab:slack-margins} and~\ref{tab:closure-tail}.
\end{proof}

\paragraph{Local $99/100$ coefficient margins.}
At $t=290029/400000$, for each listed coefficient $E_i$ we set $U_i=\lfloor10^6E_i\rfloor+1$; thus $E_i<U_i/10^6\le99/100$, with no rounded-down upper bounds.
\par
\begin{table}[htbp]
\centering\small
\caption{Exact rational bounds for the twelve local coefficient cases.}
\label{tab:slack-margins}
\begin{tabular}{rllr}
$i$ & configuration & coefficient & $U_i$\\\hline
1 & Isolated vertex & $t$ & 725073 \\
2 & Isolated $K_2$ & $t^2$ & 525731 \\
3 & Degree-two support, $r=1$ & $2t^3$ & 762385 \\
4 & Degree-two support, $r=2$ & $t^3+2t^4$ & 933977 \\
5 & Degree-two support, $r=3$ & $t^3+3t^5$ & 982406 \\
6 & Support degree at least $4$ & $t+t^5$ & 925477 \\
7 & Double leaf, $r=1$ & $3t^4$ & 829177 \\
8 & Double leaf, $r=2$ & $2t^4+2t^5$ & 953594 \\
9 & Double leaf, $r=3$ & $2t^4+3t^6$ & 988708 \\
10 & Adjacent cubics, high arms & $2t^5+t^6+2t^7+4t^9$ & 978395 \\
11 & Adjacent cubics, low arm & $2t^5+3t^6+t^8$ & 913125 \\
12 & High-arm majorant & $t^4+2t^6+4t^7$ & 988442 \\
\end{tabular}
\end{table}
\par
The rational margin from $99/100$ is greater than $1292584/10^9$ for each of the twelve entries.  Here $r$ is the degree of the indicated other neighbor; the degree tails follow from $2/3<t<3/4$ and the boundary inequalities in the separate closure/tail certificate.  These comparisons establish coefficient arithmetic only: their use for graphs requires the stated covers and deletion charges.

\section{Weighted Cubic Support with a Degree-Two Arm}\label{app:low-arm}

\subsection{Setup and reduction of external leaves}

Assume~\eqref{eq:weighted-IH} and suppose a leaf $p$ has a cubic support $v$ and a degree-two neighbor $u$:
\begin{equation}\label{eq:low-arm-setup}
 N(p)=\{v\},\qquad N(v)=\{p,u,w\},\qquad N(u)=\{v,x\}.
\end{equation}
The vertices $p,v,u,w,x$ are distinct. We show that $m(G)<\Phi(G)$. Suppose otherwise. The local-slack lemma excludes $\deg(w)=1$ and $\deg(x)=1$. Write $k=\deg(w)\ge2$. Every external $y\in N(w)\setminus\{v\}$ satisfies
\begin{equation}\label{eq:ext-deg2}
 \deg(y)\ge2.
\end{equation}
Indeed, a leaf $y$ would make $w$ a noncubic leaf support, a cubic support with two leaves, or a cubic leaf support adjacent to $v$, all excluded by Lemma~\ref{lem:weighted-local-slack}.

\subsection{Ordered blocker cover and conditioned external injection}

Every maximal induced matching selects $pv$, $vu$, $vw$, $ux$, or an external edge $wy$ while omitting $ux$: otherwise the leaf edge $pv$ would be unblocked. The first four branches have losses $4,5,k+3,\deg(x)+3$, respectively; for $ux$, deleting $v$ isolates $p$.

For an external $y$, put $\mathcal F_y=\{M\in\cM(G):wy\in M,\ ux\notin M\}$ and $R=V(G)\setminus(N[w]\cup N[y])$. The vertex $p$ lies outside the selected-edge deletion and becomes isolated because $v$ is deleted. Also $u\in R$: $wu$ would form a triangle and $yu$ would form the four-cycle $vuywv$. The only possible edge at $u$ in $G[R]$ is $ux$, which the family omits. The selected-edge bijection followed by deletion of isolated $p$ and terminal-free deletion of $u$ gives an injection
\[
 \mathcal F_y\hookrightarrow\cM\bigl(G[R\setminus\{p,u\}]\bigr).
\]
Triangle-freeness gives $|N[w]\cup N[y]|=k+\deg(y)$, so the original loss is at least $k+\deg(y)+2\ge k+4$. In particular,
\begin{equation}\label{eq:cond-ext}
 |\mathcal F_y|\le\Phi(G)t^{k+\deg(y)+2}\le\Phi(G)t^{k+4}.
\end{equation}
The terminal-free map here is an injection, not a claimed bijection.

\subsection{Far endpoint of degree at least three}\label{app:low-arm-high-x}

If $\deg(x)\ge3$, the $ux$ branch loses at least six vertices. The cover gives
\[
 \frac{m(G)}{\Phi(G)}\le t^4+t^5+t^6+t^{k+3}+(k-1)t^{k+4}.
\]
For $k=2$ this is $t^4+2t^5+2t^6<1$. For $k\ge3$ the $k$-dependent tail decreases, since its consecutive difference has the sign of $(t-1)+(1-k(1-t))t$, at most $(t-1)+(3t-2)t<0$. Its maximum is therefore at $k=3$, giving $t^4+t^5+2t^6+2t^7<1$.

\subsection{Far endpoint of degree two}\label{app:low-arm-deg2-x}

Suppose $N(x)=\{u,b\}$, where $b\ne v$ by triangle-freeness. The $ux$ branch loses at least five vertices. We distinguish whether $wb$ is an edge.

\paragraph{Closed continuation: $wb\in E(G)$.}
If $y\ne b$, selecting $wy$ deletes $v,b$, while $u,x$ survive and form an isolated $K_2$ in the residual. Indeed, $wu\notin E(G)$ by triangle-freeness, $yu,wx\notin E(G)$ by $C_4$-freeness, and $yx\notin E(G)$ because $N(x)=\{u,b\}$. Every maximal residual matching must select $ux$, so $\mathcal F_y=\varnothing$. The only possible conditioned family is $\mathcal F_b$, bounded by~\eqref{eq:cond-ext}. For $k\ge3$ the coefficient is at most $t^4+2t^5+t^6+t^7<1$. For $k=2$, $N(w)=\{v,b\}$; selecting $ux$ deletes $v,u,x,b$ and isolates both $p$ and $w$, so the improved loss is six and the coefficient is at most $t^4+2t^5+2t^6<1$.

\paragraph{Open continuation: $wb\notin E(G)$.}
Every external $y$ differs from $b$. The vertices $u,x$ survive selection of $wy$: $wu\notin E(G)$, $yu,wx\notin E(G)$ as above, and $yx\notin E(G)$ since $N(x)=\{u,b\}$. Remove also the isolated $p$ and write
\[
 S_0=N[w]\cup N[y]\cup\{p\},\qquad H=G-S_0,\qquad |S_0|=k+\deg(y)+1\ge k+3.
\]
If $b\notin V(H)$, the surviving edge $ux$ is an isolated $K_2$ and $\mathcal F_y=\varnothing$. If $b\in V(H)$, then $N_H(u)=\{x\}$ and $N_H(x)=\{u,b\}$. Every proper induced subgraph of $H$ is a proper induced subgraph of the original $G$, so it inherits~\eqref{eq:weighted-IH}. With $d=\deg_H(b)\ge1$, Lemma~\ref{lem:avoid-deg2-leaf} yields
\[
 |\mathcal F_y|\le d\,\Phi(H)t^{d+2}
 \le d\,\Phi(G)t^{k+d+5}\le3\Phi(G)t^{k+8}.
\]
The inner loss $d+2$ is disjoint from $S_0$: selecting $ba$ deletes $N_H[b]$; if $a=x$ it also deletes $u$, and otherwise $u$ survives isolated after $x$ is deleted. Thus no original vertex is charged twice.

Summing over the $k-1$ external neighbors gives
\[
 \frac{m(G)}{\Phi(G)}\le t^4+2t^5+t^{k+3}+3(k-1)t^{k+8}
 \le t^4+3t^5+3t^{10}<1.
\]
The ratio of consecutive $k$-dependent tails is $t(1+3kt^5)/(1+3(k-1)t^5)$; it decreases for $k\ge2$ and is less than one at $k=2$. In particular, $t^5$ is not replaced by $1/5$. The exact strict inequalities for all these branches are recorded in Table~\ref{tab:closure-tail}.

\subsection{Exact rational closure and tail margins}

The degree-tail boundaries and all four low-arm closure coefficients above are certified at $t=290029/400000$ in Table~\ref{tab:closure-tail}; its rational entries also include the later slack-transfer and two-witness closures.
\paragraph{Closure coefficients and tail boundaries.}
At $t=290029/400000$, set $U_i=\lfloor10^6E_i\rfloor+1$ for the listed closure coefficient $E_i$.  Then $E_i<U_i/10^6\le1$, with all six exact margins to $1$ greater than $1299250/10^9$.  Each of the sixteen displayed tail and range expressions is greater than $2681988/10^9$.
\par
\begin{table}[htbp]
\centering\small
\caption{Closure coefficients and positive tail and range margins.}
\label{tab:closure-tail}
\begin{tabular}{rllr}
$i$ & case & coefficient & $U_i$\\\hline
1 & Low arm, $k=2$ & $t^4+2t^5+2t^6$ & 967817 \\
2 & High $x$, $k=3$ & $t^4+t^5+2t^6+2t^7$ & 978130 \\
3 & Closed low arm, $k\ge3$ & $t^4+2t^5+t^6+t^7$ & 927868 \\
4 & Open low arm, $k=2$ & $t^4+3t^5+3t^{10}$ & 998091 \\
5 & Local slack transfer & $t+\tfrac{99}{100}t^4$ & 998701 \\
6 & Two witnesses & $t+t^6+2t^9$ & 981161 \\
\end{tabular}
\par\smallskip
\[
\begin{gathered}
 t,\ t-\tfrac23,\ \tfrac34-t,\ 3-4t,\ 1-\tfrac43t,\ 3t^2-1,\ 3t-2,\ \tfrac32t-1,\\
 2t-1,\ 3t^3-2t^2,\ 1-t^3-t^4-t^5,\ 1-t-(3t-2)3t^3,\\
 1-t-(2t-1)t^2,\ 1-t-(3t-2)t,\ 1+3t^5-t(1+6t^5),\\
 1-\frac{t(1+6t^5)}{1+3t^5}.
\end{gathered}
\]
\end{table}
\par
In particular $4t<3$ clamps terminal degrees at five, and $t^3+t^4+t^5<1$ controls the $B,D,I$ recurrence from length $12$.  The ratios $t(1+3kt^5)/(1+3(k-1)t^5)$ decrease for $k\ge2$, so the open-arm ratio is largest at $k=2$; no substitution of $1/5$ for $t^5$ is made.  Exact values and margins, including the fifth-power comparisons proving $2/3<5^{-1/5}<29/40$, are in the accompanying machine-readable certificate.  These checks do not establish the graph covers or induction.

\section{Weighted Residual Geometry and Two-Witness Correction}\label{app:two-witness}

Suppose~\eqref{eq:weighted-IH}, $m(G)\ge\Phi(G)$, and a leaf $p$ has cubic support $v$ with $N(v)=\{p,u,w\}$. The local-slack lemma and Appendix~\ref{app:low-arm} leave the case $k=\deg(u)\ge3$ and $j=\deg(w)\ge3$. Every external neighbor of either arm has degree at least two: otherwise the arm is a noncubic leaf support or a cubic leaf support adjacent to $v$, contradicting Lemma~\ref{lem:weighted-local-slack}.

\subsection{Forcing the two witnesses}

Consider the ordered cover by $pv,vu,vw$, external $ux$, and external $wy$ conditioned on avoiding all external $u$-edges. If every external neighbor of $u$ has degree at least three, the five kinds of branch lose at least $4,k+3,j+3,k+4,j+4$ original vertices. For an external $ux$, the selected-edge deletion has size $k+\deg(x)\ge k+3$ and also isolates $p$. For the conditioned $wy$ family, the selected-edge deletion has size $j+\deg(y)\ge j+2$; $p$ is isolated, and $u$ lies outside it because $wu$ would form a triangle and $yu$ a four-cycle. No selected edge touches $u$: the external $u$-edges are omitted, and $vu$ conflicts with $wy$. Deleting $u$ is therefore an injection. The resulting coefficient is at most
\[
 t^4+t^{k+3}\bigl(1+(k-1)t\bigr)
     +t^{j+3}\bigl(1+(j-1)t\bigr)
 \le t^4+2t^6+4t^7<1.
\]
The degree tails decrease for degrees at least three by $(t-1)+(3t-2)t<0$. This contradicts nonstrictness. Interchanging the arms shows that both have an external degree-two neighbor. Choose $x\in N(u)\setminus\{v\}$ and $y\in N(w)\setminus\{v\}$ with $N(x)=\{u,a\}$ and $N(y)=\{w,b\}$.

\begin{lemma}[Residual leaf geometry]\label{lem:res-leaf-geom}
Let $H=G-N[v]=G-\{p,v,u,w\}$. The vertices $x,a,y,b$ survive in $H$, and $N_H(x)=\{a\}$, $N_H(y)=\{b\}$, with $x\ne y$.
\end{lemma}
\begin{proof}
The vertex $x$ is not $p,v,u$ by the given adjacencies, and $x\ne w$ since $vuwv$ would be a triangle. Its other neighbor $a$ is not $p$ or $u$ by the prescribed neighborhoods, not $v$ since $vuxv$ would be a triangle, and not $w$ since $vuxwv$ would be a four-cycle. Thus $x,a$ survive. The argument for $y,b$ is symmetric. Their residual neighborhoods are as stated, and $x=y$ would give the four-cycle $vuxwv$.
\end{proof}

Every induced subgraph of $H$ is a proper induced subgraph of $G$. If $H$ had a configuration covered by Lemma~\ref{lem:weighted-local-slack}, the selected/omitted-$pv$ cover would give
\[
 m(G)<\Phi(G)\bigl(t+(99/100)t^4\bigr)<\Phi(G),
\]
a contradiction. Thus $H$ has no isolated vertex, every leaf has a cubic support with no second leaf neighbor, and no two cubic leaf supports are adjacent. In particular $a,b$ are distinct nonadjacent cubic vertices. Since $y$ is a leaf whose sole neighbor $b$ is neither $a$ nor adjacent to $a$, it survives in $H_{xa}$; symmetrically, $x$ survives in $H_{yb}$. All these conclusions use the weighted local slack on $H$ and its inherited proper-subgraph hypothesis, not an unweighted estimate.

\subsection{The conflict-graph correction}

For a finite simple graph $K$, let $\operatorname{MIS}(K)$ denote its inclusion-maximal independent sets. Fix $e\in V(K)$, put $R=V(K)\setminus N_K[e]$ and $B=N_K(e)$, and let $\mathcal B$ be the maximal independent sets of $K[R]$ that do not dominate all vertices of $B$. Then
\[
 |\operatorname{MIS}(K)|\le |\operatorname{MIS}(K-e)|+|\mathcal B|.
\]
Indeed, maximal independent sets omitting $e$ embed in $\operatorname{MIS}(K-e)$ and meet $B$; maximal independent sets of $K[R]$ that dominate $B$ also embed in $\operatorname{MIS}(K-e)$, but avoid $B$. Their images are disjoint. The selected-$e$ sets are in bijection with $\operatorname{MIS}(K[R])$.

If $f,g\in R$ together dominate $B$, then every set in $\mathcal B$ omits $f$ or $g$. Apply this to the edge-conflict graph $K=C(G)$, with $e=pv$, $f=xa$ and $g=yb$. We have $K-e\cong C(G-p)$ and $K[R]\cong C(H)$. Every edge conflicting with $pv$ other than $pv$ touches $u$ or $w$, and consequently conflicts with $xa$ or $yb$. Hence
\begin{equation}\label{eq:two-witness}
 m(G)\le m(G-p)+\bigl|\{M\in\cM(H):xa\notin M\text{ or }yb\notin M\}\bigr|.
\end{equation}

Partition the correction family into three disjoint masks. If neither $xa$ nor $yb$ is selected, no edge touches the leaves $x,y$ and terminal-free deletion injects the family into $\cM(H-\{x,y\})$: the inner loss is two. If $xa$ is selected and $yb$ omitted, the selected-edge bijection deletes $N_H[a]$, four vertices; $y$ survives and no selected edge touches it, so deleting $y$ is an injection and the inner loss is five. The third mask is symmetric. The four vertices deleted in forming $H$ are disjoint from each inner deletion. Thus the original losses are $1,6,9,9$, including the $G-p$ term, and
\[
 m(G)\le\Phi(G)\bigl(t+t^6+2t^9\bigr)<\Phi(G),
\]
contradicting the assumption. Every induction application is to a proper induced subgraph of $G$, including the empty residual. The five-vertex injection by itself does not assert an unrestricted numerical bound for an arbitrary graph; the weighted bounds used here come from~\eqref{eq:weighted-IH} on these actual residuals.

The rational slack and closure certificates are given in Tables~\ref{tab:slack-margins} and~\ref{tab:closure-tail}; the finite arithmetic does not replace the graph covers and injections proved above.

\begingroup
\small
\setlength{\parskip}{0pt}

\endgroup

\end{document}